\documentclass[reqno,a4paper,11pt]{amsart}

\usepackage{graphicx}
\usepackage[utf8]{inputenc}
\usepackage{amssymb}
\usepackage{epstopdf}
\usepackage{amsmath}
\usepackage{amsthm}
\usepackage{mathtools}
\usepackage{xcolor}
\usepackage{comment}
\usepackage{subcaption}
\usepackage[colorlinks]{hyperref}
\hypersetup{
    colorlinks = true,
    urlcolor   = black,
    citecolor  = blue,
    linkcolor  = blue
}
\usepackage{calc}

\usepackage[a4paper,textwidth=160mm,top=25mm,bottom=25mm,centering]{geometry}

\mathtoolsset{showonlyrefs}

\newtheorem{theorem}{Theorem}[section]

\newtheorem{prop}[theorem]{Proposition}
\theoremstyle{definition}
\newtheorem{definition}[theorem]{Definition}
\newtheorem{remark}[theorem]{Remark}

\numberwithin{equation}{section}

\def\R{{\mathbb R}}

\def\R{{\mathbb R}}
\def\0{\Omega}
\def\d{{\rm d}}
\def\dx{\,{\rm d}x}
\def\dy{\,{\rm d}y}
\def\ds{\,{\rm d}s}
\def\dt{\,{\rm d}t}

\def\C{\mathbb{C}}
\def\D{{\rm D}}

\def\pd{\partial}

\DeclareMathOperator{\E}{e}

\def\I{\mathrm{i}}
\def\p{\partial}

\begin{document}

\title[Stability of stratified laminar flows]
{Linear and nonlinear stability of stratified laminar flows with a free surface}

\author[J. Chu, Q. Ding and L. Roberti]{Jifeng Chu$^{1}$, Qixing Ding$^{2}$ and Luigi Roberti$^{3,*}$}


\thanks{$^*$Corresponding author}
\thanks{\emph{E-mail addresses:} \href{mailto:jifengchu@126.com}{jifengchu@126.com} (J. Chu); \href{mailto:qixingding@163.com}{qixingding@163.com} (Q. Ding); \href{mailto:roberti@ifam.uni-hannover.de}{roberti@ifam.uni-hannover.de} (L. Roberti)}

\maketitle




\vspace{-0.5cm}

{\footnotesize
 \centerline{$^1$School of Mathematics, Hangzhou Normal University,}
 \centerline{Hangzhou 311121, China}
}

\medskip

{\footnotesize
 \centerline{$^2$School of Mathematics and Statistics, Shanghai Polytechnic University,}
 \centerline{Shanghai 201209, China}
}

\medskip

{\footnotesize
 \centerline{$^3$Institut f\"ur Angewandte Mathematik, Leibniz Universität Hannover,}
 \centerline{Welfengarten 1, 30167 Hannover, Germany}
} 

\begin{abstract} 
We consider the incompressible stratified Euler equations with a free surface and over a flat impermeable bed. We prove that laminar flows with a strictly negative vertical density gradient are linearly stable in $L^2$ with respect to periodic perturbations with a free boundary if and only if the horizontal velocity is constant, in which case they are also nonlinearly stable. 
\end{abstract}

\section{Introduction}

Variational techniques have had broad applications in fluid dynamics for a long time, especially as a means to study the stability properties of classes of steady flows. Foundational nonlinear stability results using conserved quantities were established by Arnold \cite{Arn65,Arn69} in the 1960s; these results went well beyond the classical linear stability analysis of parallel shear flows, including the inflection-point criterion, developed by Lord Rayleigh in 1880 \cite{Ray80}. We refer to \cite{Hol85} for an overview and several applications of Arnold's method. 

A simple but important class of stationary flows of the two-dimensional incompressible Euler equations consists of laminar or shear flows, where the velocity is horizontal and depends only on the vertical variable. The stability of such flows for constant density, with respect to various classes of perturbations, is a classical problem with a long history; see, for example, \cite{DraHow66,DraRe81,FriHow98,Lin55,Lin03} and the references therein for an overview of the main results in this setting. These ideas (especially those of \cite{Lin03}) were generalized in \cite{HurLin08, HurLin13} to the more challenging situation of periodic perturbations with a free surface. This yielded sufficient conditions for the linear instability of certain classes of shear flows with one or more inflection values. However, a straightforward generalization of Lord Rayleigh's inflection-point criterion to the free-surface case is not available; indeed, as shown in \cite{LiuZen25}, shear flows without inflection points can still be spectrally unstable in the presence of a free surface.

On the other hand, it is natural to ask what implications the presence of density stratification might have on the stability of steady flows. Although constant density is a reasonable approximation for water in many circumstances, in reality stratification is often present as a consequence of, for instance, salinity, temperature, pressure, and topography, especially at sea or in the ocean, even though density gradients are typically relatively small (see, e.g., \cite{Val17}). Stratification effects can also account for the formation of internal waves, for which buoyancy provides the restoring force. The presence of density stratification, even in incompressible flows (where the density is transported with the flow), is a factor of significant complication for the analysis. A testament to this is the fact that the well-posedness theory for the initial-value problem of the two-dimensional incompressible Euler equations with a free surface over an impermeable bed is relatively well developed for constant density (see, for example, the breakthrough paper \cite{Wu97}---later extended in \cite{CouShk07,Lan05,Wu09}---on the local well-posedness theory in Sobolev spaces, as well as \cite{IonPus15} for the global well-posedness of solutions with small initial data and higher regularity and the recent work \cite{Ifr26} for the global well posedness of low-regularity solutions with localized initial data), but results in this direction for variable density are far more scarce (cf. \cite{Fra25}). For some classical works on the stability of stratified shear flows in a rigid channel, see, for instance, \cite{Haz72,Hol62,How61,Mil61,Tay31}. More recent work has also dealt with a particular class of shear flows, namely Couette flows, and in particular with the phenomenon of inviscid damping, caused by vorticity mixing, whereby explicit estimates on the decay rate can be obtained. We refer the reader to, e.g., \cite{Bed19,Bia22,YanLin18} for some recent progress. Nonlinear stability of stratified shear flows in a fixed domain was studied in \cite{AbaHolMarRat86} under restrictions on the density perturbations. More recently, Lin, Wang and Zeng \cite{LinWanZen26} constructed local unstable manifolds for certain shear flows with weak stratification. Moreover, when dealing with stability issues, an approach that has lately gained popularity is to forfeit the full Euler equations in favor of the Boussinesq equations, which arise from the Euler equations as an approximation when the variation of density is assumed to be small compared to the effects of gravity. Among other advantages, this allows consideration of the stability of three-dimensional shear flows and provides a setting where the machinery for linear inviscid damping can be applied with considerable success; see \cite{Cot26,EncNua26} and the references therein.

To the best of our knowledge, no results are available in the literature for the stability of shear or laminar flows with stratification with respect to perturbations with a free surface. In this work, we aim to provide the first treatment of such a stability problem in the setting of periodic perturbations of a laminar flow with an arbitrary velocity profile and stable stratification (that is, a depth-dependent density that increases with depth). The result is formulated in terms of the stream function $\psi$, the free surface $\eta$ and the density $\varrho$. After establishing the existence and uniqueness of global weak solutions in $H^1\times L^2\times L^2$ of the linearization of the stratified problem around a general laminar flow, we discover that these flows are linearly stable in $H^1\times L^2\times L^2$ if and only if their horizontal velocity is constant (in other words, the laminar flow has no shear). Our proof relies on careful energy estimates that lead to stability in an energy norm---whose exact choice can be justified through a variational argument---in the case of constant horizontal velocity and to instability otherwise. Even more remarkably, by a further variational argument we go on to establish nonlinear stability (in an appropriate sense) in the case of linear stability.

The paper is organized as follows. In §~\ref{sec preliminaries}, we present the governing equations, provide a set of flow invariants that will be useful in many places later on, and give an overview of the main result. Then, §~\ref{sec:laminar} deals with the stability of laminar flows with strictly decaying density: in §~\ref{sec linear stability} we establish the global existence and uniqueness of weak solutions to the linearized equations and prove that such flows are linearly stable with respect to perturbations with a free surface and the same period if and only if the horizontal velocity is constant, and in §~\ref{sec nonlinear stability} we prove that in the latter case we can also obtain nonlinear stability.

\section{Preliminaries} \label{sec preliminaries}

\subsection{The governing equations}

Let us fix a Cartesian coordinate system $(x,y)$ of $\R^2$, where $x$ is the horizontal and $y$ the vertical direction, respectively, with the $y$-axis pointing upwards. The fluid domain is supposed to be bounded below by a flat impermeable bed situated at the depth $y=-d$, for some $d>0$, and above by a free surface, which we assume to be of the form $\{y=\eta(x,t)\}$ for a sufficiently regular function $\eta>-d$. We denote the free surface and the flat bed by
\begin{equation}
    S_\eta(t) = \{y = \eta(x,t)\} \quad \text{and} \quad B = \{y=-d\},
\end{equation}
respectively. Furthermore, we denote by $u$ and $v$ the components of the velocity field in the $x$ and $y$ directions, respectively, by $\varrho$ the density, and by $p$ the pressure. All these functions are assumed to be periodic in the variable $x$. Without loss of generality, we may assume that the period is $2\pi$ (however, see Remark~\ref{scaling} for a note on the role of this scaling). A periodic cell of the fluid domain at time $t$ is denoted by
\[
    \mathcal{R}_\eta(t) = \big\{(x,y)\in(-\pi,\pi)\times(-d,\infty) : y<\eta(x,t)\big\}.
\]

The conservation of momentum is described by Euler's equations
\begin{equation}\label{uv-1}
\left.\begin{aligned}
\varrho(u_t+uu_{x}+vu_{y}) &= -p_{x} \\
\varrho(v_t+uv_{x}+vv_{y}) &= -p_{y}-g\varrho
\end{aligned}\;
\right\}\quad \text{in }\mathcal{R}_\eta,
\end{equation}
where $g>0$ is the gravitational acceleration. The incompressibility of the fluid is mathematically represented by the requirement that the vector field $(u, v)$ be divergence free for all time:
\begin{equation}\label{Incompress}
u_x+v_y=0 \quad \text{in }\mathcal{R}_\eta.
\end{equation}
In an incompressible fluid, mass conservation implies that the density $\varrho$ remains constant for a fluid particle following the flow, as stated by the continuity equation
\begin{equation}\label{density}
\varrho_t+u \varrho_x+v \varrho_y=0 \quad \text{in }\mathcal{R}_\eta.
\end{equation}

The equations of motion are complemented by the following boundary conditions. On the one hand we have the dynamic boundary condition
\begin{equation}\label{dynamic}
p=p_{\rm atm}\quad \mbox{on } S_\eta,
\end{equation}
where $p_{\rm atm}$ is the constant atmospheric pressure, and on the other hand we also have the kinematic boundary conditions
\begin{equation}\label{kbc}
    v=\eta_{t}+u\eta_x\quad \mbox{on}~S_\eta,
\end{equation}
and
\begin{equation}\label{imp}
    v=0\quad \mbox{on}~B,
\end{equation}
respectively. The condition \eqref{dynamic} effectively decouples the motion of the water from that of the air above, while \eqref{kbc} expresses the fact that the free surface of the water consists at all times of the same particles and \eqref{imp} describes the impermeability of the flat bed.

Because of the incompressibility condition \eqref{Incompress}, we can introduce a stream function $\psi(x,y,t)$ such that
\[
\psi_x=-v \qquad \text{and} \qquad \psi_y=u.
\]
The stream function is defined only up to an arbitrary function of time. However, \eqref{kbc} and \eqref{imp} imply that, at each fixed time $t$, the function $\psi(\cdot,\cdot,t)$ is constant on $B$, so we may fix the additive gauge by requiring
\begin{equation}
    \psi \equiv 0 \quad \text{on }B
\end{equation}
at all times. Also, we note that \eqref{kbc} implies
\begin{equation}
    \frac{\d}{\d t}\int_{-\pi}^\pi \eta(x,t)\,\d x = -\int_{-\pi}^\pi\frac{\pd}{\pd x}(\psi(x,\eta(x,t),t))\dx = 0,
\end{equation}
so we may assume without loss of generality that
\begin{equation} \label{average_eta}
    \int_{-\pi}^\pi \eta(x,t)\,\d x = 0 \qquad \text{for all $t$}
\end{equation}
by simply fixing $d$ accordingly.

The free-surface Euler flow of problem \eqref{uv-1}--\eqref{imp} is characterized by several invariants, of which the following proposition collects those that will be relevant for our subsequent discussion. For the sake of completeness, we also provide the proof of their conservation.

\begin{prop} \label{prop invariants}
    Let $(u,v,\eta,\varrho,p)$ solve the free surface problem \eqref{uv-1}--\eqref{imp}, and let $\psi$ be a stream function for $u$ and $v$. Then the following quantities are time-independent:
    \begin{itemize}
        \item[(i)] Total (kinetic and gravitational potential) energy:
        \[\mathcal{E}(\psi,\eta,\varrho)=\iint_{\mathcal{R}_\eta}\varrho\biggl(\frac{|\nabla\psi|^2}{2}+g(y+d)\biggr)\dy\dx.\]
        \item[(ii)] Horizontal momentum:
        \[\mathcal{M}(\psi,\eta,\varrho) = \iint_{\mathcal{R}_\eta}\varrho\psi_y\dy\dx.\]
        \item[(iii)] the following Casimir invariant: 
        \begin{equation}\label{Casimir1}
            \mathcal{F}(\psi,\eta,\varrho)=\iint_{\mathcal{R}_\eta} F(\varrho) \dy\dx,
        \end{equation}
        where $F$ is a $C^2$-function (the special case $F(s) = s$ yields the total mass).
    \end{itemize}
\end{prop}
\begin{proof}
Denote by
\begin{equation}
    \frac{\D}{\D t} = \frac{\p}{\p t} + u\frac{\p}{\p x} + v\frac{\p}{\p y}
\end{equation}
the material derivative of the flow. Using the usual transport formula \cite{MajBer02} and Green's identity, we obtain
\begin{align*}
\frac{{\rm d}\mathcal{E}}{{\rm d}t}&=\iint_{\mathcal{R}_\eta}\frac{\D}{\D t}\Big(\varrho\frac{u^2+v^2}{2}\Big)\dy\dx
+g\iint_{\mathcal{R}_\eta}\frac{\D}{\D t}(\varrho (y+d))\dy\dx\\
&=-\iint_{\mathcal{R}_\eta}(up_{x}+vp_{y}+g\varrho v)\dy\dx+\iint_{\mathcal{R}_\eta}g\varrho v\dy\dx\\
&=-\iint_{\mathcal{R}_\eta}(up_{x}+vp_{y})\dy\dx = -\iint_{\mathcal{R}_\eta}[(up)_x+(vp)_y-p(u_{x}+v_{y})]\dy\dx\\
&=-\iint_{\mathcal{R}_\eta}[(up)_x+(vp)_y]\dy\dx = \int_{\p\mathcal R_\eta}p(v\dx-u\dy) \\
&= -p_{\rm atm}\int_{-\pi}^{\pi}(v-u\eta_x)\dx =-p_{\rm atm}\frac{\partial}{\partial t}\int_{-\pi}^{\pi}\eta\dx=0 .
\end{align*}

To see that $\mathcal{M}(\psi,\eta,\varrho)$ is invariant, we compute
\begin{align*}
\frac{{\rm d}\mathcal{M}}{{\rm d}t}&=\iint_{\mathcal{R}_\eta}\varrho\frac{\D}{\D t}(u)\dy\dx+
\iint_{\mathcal{R}_\eta}u\frac{\D}{\D t}(\varrho)\dy\dx\\
&=\iint_{\mathcal{R}_\eta}\varrho(u_{t}+uu_{x}+vu_{y})\dy\dx = -\iint_{\mathcal{R}_\eta}p_{x}\dy\dx \\
&=-\int_{\p\mathcal R_\eta}p\dy=p_{\rm atm}\int_{-\pi}^{\pi}\eta_x\dx=0.
\end{align*}

The property $\frac{{\rm d}\mathcal{F}}{{\rm d}t}=0$ follows immediately from \eqref{density}.
\end{proof}

\subsection{Main result} \label{sec main results}

The main result of the paper concerns the stability of laminar flows with stratification. For given $\underline{u}\in C^1([-d,0])$ and $\underline{\varrho}\in C^2([-d,0])$ with $\underline{\varrho}$ on $[-d,0]$, the flow
\begin{equation} \label{laminar flow}
    (u,v,\eta, \varrho,p) = (\underline{u},0, 0, \underline{\varrho},\underline{p}),
\end{equation}
where
\begin{equation} \label{laminar pressure}
    \underline{p}(y) = p_{\rm atm}+g\int_y^0\underline{\varrho}(r)\,{\rm d}r,
\end{equation}
is a solution of \eqref{uv-1}--\eqref{imp}; such a solution is called a laminar flow with stratification. We will linearize the Euler equations \eqref{uv-1}--\eqref{imp} around the laminar solution \eqref{laminar flow}--\eqref{laminar pressure}, introduce a stream function $\psi$, and write a weak formulation for the linearized equations. We then have the following result, which is formulated more precisely in Theorems~\ref{linear stability stratified laminar},~\ref{linear stability laminar} and~\ref{nonlinear_stability}:

\begin{theorem} \label{thm main result}
The linearization of the Euler equations \eqref{uv-1}--\eqref{imp} around the stratified laminar flow \eqref{laminar flow}--\eqref{laminar pressure} possesses a unique global weak solution (in the sense of Definition~\ref{def weak solutions} below) for every initial perturbation in the space
\begin{equation} \label{space H}
    \mathbb H\coloneqq \bigl\{(\psi,\eta,\varrho)\in H^1_{\rm per}(\mathcal R_0)\times L^2_{\rm per}(-\pi,\pi)\times L^2_{\rm per}(\mathcal R_0) : \psi|_B = 0\bigr\},
\end{equation}
where the subscript ``per" denotes 2$\pi$-periodicity in the first variable. If, in addition, $\underline{\varrho}'<0$ everywhere, then the laminar flow \eqref{laminar flow}--\eqref{laminar pressure} is linearly stable in $\mathbb{H}$ with respect to periodic perturbations with a free surface if and only if $\underline{u}$ is constant, in which case it is also nonlinearly stable (in the sense specified in Theorem~\ref{nonlinear_stability}).
\end{theorem}

The key to the (in)stability claim will be some energy estimates, which will show that a certain energy $\mathcal{E}_{\rm lin}$ (equivalent to the square of the standard norm on $\mathbb H$) is conserved for constant $\underline u$ but grows without bound in time when $\underline{u}$ is not constant. Then, a variational interpretation of $\mathcal{E}_{\rm lin}$ in terms of the conservation laws of Proposition~\ref{prop invariants} will guide us towards the nonlinear stability for constant $\underline u$.

\section{Main results} \label{sec:laminar}

The motivation for the ideas of the subsequent discussion about the stability of stratified laminar flows stems from the following simple observation about the nonlinear stability of such flows when the density and the velocity are constant. From now on, the subscript ``per" attached to function spaces will always denote 2$\pi$-periodicity in the first variable, as before. Moreover, we will often use the notations
\begin{equation}
    \int_{S_\eta}f\dx \coloneqq \int_{-\pi}^\pi f|_{y=\eta}\dx, \quad \int_{B}f\dx \coloneqq \int_{-\pi}^\pi f|_{y=-d}\dx.
\end{equation}
We should point out that, as we pointed out briefly in the introduction, there is a local well-posedness theory in $H^3$ for the water wave problem with constant density (see \cite{CouShk07} for details; note also that functions in a Sobolev space with exponent $\geq 3$ are $C^1$ by Sobolev embeddings), with global existence for additional assumptions on the localization and, possibly, the regularity of the initial data \cite{Ifr26,IonPus15}.

\begin{prop} \label{stability constant density}
Let $(u,v,\eta,p)$ be a solution of \eqref{uv-1}--\eqref{imp} for constant density $\varrho\equiv 1$ and constant $\underline{u}\in\R$, with maximal time of existence $T>0$, and let $(\underline{u},0,0,\underline{p})$ be the laminar solution \eqref{laminar flow}--\eqref{laminar pressure} with $\underline{\varrho} \equiv 1$. Then
\begin{equation}
    \mathcal{D}(t) = \mathcal{D}(0) \quad \text{for all} \quad t\in (0,T),
\end{equation}
where
\begin{equation}
    \mathcal{D}(t) \coloneqq \iint_{\mathcal{R}_\eta}\bigl[(u(x,y,t)-\underline{u})^2 + v(x,y,t)^2\bigr]\dy\dx + g\int_{-\pi}^\pi\eta(x,t)^2\dx.
\end{equation}
\end{prop}
\begin{proof}
Let $\underline{\psi}(y) \coloneqq \underline{u}(y+d)$, $y\in [-d,\infty)$. Consider the functional
\begin{equation}
    \mathcal{L}(\psi,\eta) = \iint_{\mathcal{R}_\eta}\left[\frac{|\nabla(\psi-\underline{\psi})|^2}{2} + gy\right]\d y\dx,
\end{equation}
defined, for instance, for $\eta\in H^3_{\rm per}([-\pi,\pi])$, with $\eta > -d$ and $\int_{-\pi}^\pi\eta\dx=0$, and $\psi\in H^4(\mathcal R_\eta)$. This functional is conserved along solutions of \eqref{uv-1}--\eqref{imp}, if $\psi$ is a corresponding stream function; in fact, with the notation of Proposition~\ref{prop invariants},
\[
\mathcal L(\psi,\eta)=\mathcal E(\psi,\eta,1)-\underline u\,\mathcal M(\psi,\eta,1)-\iint_{\mathcal R_\eta} \left(gd-\frac{\underline u^2}{2}\right)\dy\dx,
\] 
and the last integral is easily seen to be conserved. The laminar solution $(\underline{\psi},0)$ is a critical point of $\mathcal{L}$, because the first variation of $\mathcal{L}$ at $(\psi,\eta)$ in the direction $(\hat{\psi},\hat\eta)$ is computed as
\begin{equation}
\begin{aligned}
    \delta\mathcal{L}(\psi,\eta)(\hat\psi,\hat\eta) &= \frac{\d}{\d \varepsilon}\mathcal{L}(\psi+\varepsilon\hat\psi,\eta+\varepsilon\hat\eta)\bigg|_{\varepsilon=0} \\
    &= \int_{S_\eta}\left[\frac{|\nabla(\psi-\underline{\psi})|^2}{2} + gy\right]\hat\eta\dx + \iint_{\mathcal{R}_\eta}\nabla(\psi-\underline{\psi})\cdot\nabla\hat\psi\dy\dx;
\end{aligned}
\end{equation}
substituting $(\psi,\eta) = (\underline{\psi},0)$ yields immediately $\delta\mathcal{L}(\underline{\psi},0)(\hat\psi,\hat\eta)=0$.

Now, let $\psi$ be a stream function for $(u,v)$ and note that
\begin{equation}
    \iint_{\mathcal{R}_\eta}gy\dy\dx = \frac{g}{2}\int_{-\pi}^\pi\eta^2\dx - \pi gd^2,
\end{equation}
hence
\begin{equation}
    \mathcal{L}(\psi,\eta) - \mathcal{L}(\underline{\psi},0) = \iint_{\mathcal{R}_\eta}\frac{(u-\underline{u})^2+v^2}{2}\dy\dx + \frac{g}{2}\int_{-\pi}^\pi\eta^2\dx = \frac{1}{2}\mathcal{D};
\end{equation}
since the expression on the left side is conserved along solutions, the claim follows.
\end{proof}

\subsection{Linear stability of laminar solutions} \label{sec linear stability}

Our first goal is to establish the linear stability of the laminar solution with constant horizontal velocity even in the case of varying density. To this end, we linearize the problem around a general laminar solution of the form \eqref{laminar flow}--\eqref{laminar pressure} by plugging the ansatz
\begin{equation}
    (u,v,\eta,\varrho,p) =(\underline{u},0,0,\underline{\varrho},\underline{p}) +\varepsilon(\hat u,\hat v,\hat\eta,\hat\varrho,\hat p)+o(\varepsilon) \quad \text{as }\varepsilon\to 0
\end{equation}
into \eqref{uv-1}--\eqref{imp}; this yields the linearized Euler equations
\begin{equation}\label{linearized stratified laminar equations}
\left.
\begin{aligned}
\underline{\varrho}\bigl[\hat u_t+\underline{u}\hat u_x + \underline u'\hat v\bigr]&=-\hat p_x \\
\underline{\varrho}\bigl[\hat v_t+\underline{u}\hat v_x\bigr]&=-\hat p_y-g\hat\varrho \\
\hat\varrho_t+\underline{u}\hat\varrho_x+\underline{\varrho}'\hat v&=0 \\
\hat u_x+\hat v_y&=0
\end{aligned}\;
\right\}\quad\text{in }\mathcal R_0,
\end{equation}
with boundary conditions
\begin{equation}\label{linearized stratified laminar boundaries}
\begin{aligned}
\hat v&=0 &&\text{on }B,\\
\hat\eta_t+\underline{u}\hat\eta_x&=\hat v &&\text{on }S_0,\\
\hat p&=g\underline{\varrho}(0)\hat\eta &&\text{on }S_0.
\end{aligned}
\end{equation}
The last condition follows from
\[
\hat p(x,0,t)+\underline{p}'(0)\hat\eta(x,t)=0,\qquad\underline{p}'(0)=-g\underline{\varrho}(0).
\]
The fourth equation in \eqref{linearized stratified laminar equations} implies the existence of a stream function $\hat\psi$ such that
\begin{equation} \label{perturbation stream function}
    \hat\psi_x=-\hat v  \qquad\text{and}\qquad  \hat\psi_y=\hat u;
\end{equation}
the bottom condition makes $\hat\psi$ constant on $B$ at each fixed time $t$. As before, we fix this additive function of $t$ by setting $\hat\psi=0$ there for each $t$. The pressure perturbation is determined by the momentum equations and the surface condition, because it can be eliminated from the equations by cross-differentiating and subtracting the first two equations in \eqref{linearized stratified laminar equations} and then recovered diagnostically from them. Just as for the nonlinear problem, assuming that the linearized free surface has zero mean initially implies that this will be the case at all later times. Indeed, \eqref{linearized stratified laminar boundaries} and \eqref{perturbation stream function} give
\[
    \frac{\mathrm d}{\mathrm dt}\int_{-\pi}^{\pi}\hat\eta(x,t)\dx=\int_{-\pi}^{\pi}\hat v(x,0,t)\dx - \underline{u}(0)\int_{-\pi}^\pi\hat\eta_x(x,t)\dx=-\int_{-\pi}^\pi\hat \psi_x(x,0,t)\dx=0.
\]

For later purposes, we introduce the notion of weak solutions to \eqref{linearized stratified laminar equations}--\eqref{linearized stratified laminar boundaries} in the space $\mathbb H$ defined in \eqref{space H}, which is a Banach space when equipped with the norm
\begin{equation}
    \|(\psi,\eta,\varrho)\|_{\mathbb H} \coloneqq \bigl(\|\psi\|_{H^1(\mathcal R_0)}^2+\|\eta\|_{L^2(-\pi,\pi)}^2+\|\varrho\|_{L^2(\mathcal R_0)}^2\bigr)^{1/2}.
\end{equation}
The notion of weak solution is formulated more conveniently in terms of the stream function $\psi$. Clearly, $\psi\in H^1_{\rm per}(\mathcal{R}_\eta)$ implies $(u,v)\in L^2_{\rm per}(\mathcal{R}_\eta)$, so speaking of weak solutions and, later on, stability in $\mathbb H$ in terms of the stream functions is equivalent to speaking of weak solutions and stability in $L^2$ in terms of the velocity field.

\begin{definition}\label{def weak solutions}
We say that $(\hat\psi,\hat\eta,\hat\varrho)$ is a global weak solution of \eqref{linearized stratified laminar equations}--\eqref{linearized stratified laminar boundaries} in $\mathbb H$ with initial data $(\hat\psi_0,\hat\eta_0,\hat\varrho_0)\in\mathbb H$ if, for all $T>0$, we have $(\hat\psi,\hat\eta,\hat\varrho)\in C([0,T],\mathbb H)$ and for all smooth functions $\phi,\xi\in C_{\rm per}^\infty(\overline{\mathcal{R}_0}\times[0,T])$ and $\zeta\in C^\infty_{\rm per}([-\pi,\pi]\times [0,T])$ that vanish close to $t=T$, with $\phi=0$ on $B$, the equations
\begin{align}
    &\begin{aligned} \label{weak momentum}
        &\int_0^T\!\!\iint_{\mathcal R_0}\underline\varrho\bigl(\hat\psi_x(-\phi_{tx} - \underline{u}\phi_{xx}) + \hat\psi_y(-\phi_{ty} - \underline{u}\phi_{xy})\bigr)\dx\dy\dt\\
        &\quad= \int_0^T\!\!\iint_{\mathcal{R}_0}\underline{\varrho}\underline{u}'\hat\psi_x\phi_y\dx\dy\dt + g\int_0^T\!\!\iint_{\mathcal R_0}\hat\varrho\phi_x\dx\dy\dt \\
        &\quad\quad + g\underline\varrho(0)\int_0^T\!\!\int_{-\pi}^{\pi}\hat\eta\,\phi_x(x,0,t)\dx\dt + \iint_{\mathcal R_0}\underline\varrho\nabla\hat\psi_0\cdot\nabla\phi(x,y,0)\dx\dy,
    \end{aligned} \\
    &\begin{aligned} \label{weak incompressible}
        \int_0^T\!\!\iint_{\mathcal R_0}\hat\varrho(-\xi_t-\underline{u}\xi_x)\dx\dy\dt ={}& \int_0^T\!\!\iint_{\mathcal R_0}\underline\varrho'\hat\psi_x\,\xi\dx\dy\dt\\
        &+\iint_{\mathcal R_0}\hat\varrho_0\,\xi(x,y,0)\dx\dy
\end{aligned}
\end{align}
and
\begin{equation} \label{weak BC}
    \int_0^T\!\!\int_{-\pi}^{\pi}\hat\eta(-\zeta_t-\underline{u}\zeta_x)\dx\dt = \int_0^T\!\!\int_{-\pi}^{\pi}\hat\psi(x,0,t)\zeta_x\dx\dt + \int_{-\pi}^{\pi}\hat\eta_0\zeta(x,0)\dx
\end{equation}
are satisfied.
\end{definition}

Equation \eqref{weak momentum} is obtained by testing the momentum equations (the first two equations in \eqref{linearized stratified laminar equations} with the substitution \eqref{perturbation stream function}, which takes the fourth equation in \eqref{linearized stratified laminar equations} into account) against the divergence-free vector field $(\phi_y,-\phi_x)$, integrating by parts, and using the third equation in \eqref{linearized stratified laminar boundaries}. The equations \eqref{weak incompressible} and \eqref{weak BC} are obtained by testing the third equation in \eqref{linearized stratified laminar equations} and the second equation in \eqref{linearized stratified laminar boundaries} against $\xi$ and $\zeta$, respectively, and integrating by parts. The lower boundary condition $\hat v|_B = 0$ is included in the choice of the function space ($\hat{\psi}|_B=0$) and is to be understood in the Sobolev trace sense.

\begin{theorem}\label{linear stability stratified laminar}
Suppose that $\underline{u}\in\R$ is constant and $\underline{\varrho}'(y)<0$ for all $y\in[-d,0]$. The linearized problem \eqref{linearized stratified laminar equations}--\eqref{linearized stratified laminar boundaries} has a unique global weak solution for every initial data $(\hat\psi_0,\hat\eta_0,\hat\varrho_0)\in\mathbb H$. This solution conserves the quadratic energy functional
\begin{equation}\label{laminar linear energy}
\mathcal E_{\rm lin}(\hat\psi,\hat\eta,\hat\varrho):=\frac12\iint_{\mathcal R_0}\left[\underline{\varrho}|\nabla\hat\psi|^2+\frac{g}{-\underline{\varrho}'}\hat\varrho^2\right]\dy\dx+\frac{g\underline{\varrho}(0)}2\int_{-\pi}^{\pi}\hat\eta^2\dx,
\end{equation}
so that
\[
\mathcal E_{\rm lin}(\hat\psi(t),\hat\eta(t),\hat\varrho(t))=\mathcal E_{\rm lin}(\hat\psi_0,\hat\eta_0,\hat\varrho_0)\qquad\text{for all }t\geq 0.
\]
In particular, the laminar solution \eqref{laminar flow}--\eqref{laminar pressure} with constant $\underline{u}$ is linearly stable in $L^2$: there exists a constant $C>0$, depending only on $g$, $d$ and
$\underline{\varrho}$, such that
\begin{equation}\label{laminar linear stability estimate}
    \|(\hat\psi(t),\hat\eta(t),\hat\varrho(t))\|_{\mathbb H} \leq C\|(\hat\psi_0,\hat\eta_0,\hat\varrho_0)\|_{\mathbb H}
\end{equation}
for all $t\geq 0$.
\end{theorem}

\begin{proof}
To establish the existence and uniqueness of weak solutions, we use the Fourier expansions
\[
\begin{aligned}
    (\hat\psi,\hat\varrho)(x,y,t)&=\sum_{n\in\mathbb Z}(\hat\psi_n,\hat\varrho_n)(y,t)\E^{\I nx}, & \hat\eta(x,t)&=\sum_{n\in\mathbb Z}\hat\eta_n(t)\E^{\I nx}, \\
    (\hat\psi_0,\hat\varrho_0)(x,y)&=\sum_{n\in\mathbb Z}(\hat\psi_{0,n},\hat\varrho_{0,n})(y)\E^{\I nx}, & \hat\eta_0(x)&=\sum_{n\in\mathbb Z}\hat\eta_{0,n}\E^{\I nx}.
\end{aligned}
\]
Here the subscript ``$0, n$" denotes the $n$-th Fourier coefficient of the initial data. Let
\begin{equation}
    V_d=\bigl\{f\in H^1(-d,0):f(-d)=0\bigr\},
\end{equation}
and define, for $f,h\in V_d$,
\begin{equation}
    a_n(f,h)=\int_{-d}^0 \underline{\varrho}(y) \bigl(f'(y)\overline{h'(y)}+n^2f(y)\overline{h(y)}\bigr)\dy.
\end{equation}
This is a scalar product on $V_d$, including when $n=0$. Now, fix $n\in\mathbb Z$, let $q\in C^\infty([0,T])$ vanish near $T$, and initially take $h\in V_d$ smooth. Choosing
\begin{equation}
    \phi(x,y,t) = q(t)\overline{h(y)}\E^{-\I nx}
\end{equation}
in \eqref{weak momentum} (where the bar denotes complex conjugation) selects the $n$-th Fourier mode in the $x$-integral. Therefore, dividing by $2\pi$ we obtain the identity
\begin{equation}
\begin{aligned}
    \int_0^T a_n(\hat\psi_n,h)(-q'+\I n\underline{u}q)\dt ={}& -\I ng\int_0^T\left(\int_{-d}^0\hat\varrho_n\overline h\dy + \underline{\varrho}(0)\hat\eta_n\overline{h(0)}\right)q\dt\\
    &+a_n(\hat\psi_{0,n},h)q(0),
\end{aligned}
\end{equation}
which is precisely the weak formulation of
\begin{equation} \label{momentum Fourier}
\begin{aligned}
    &a_n((\p_t+\I n\underline{u})\hat\psi_n(\cdot,t),h) = -\I ng\left(\int_{-d}^0\hat\varrho_n(y,t)\overline{h(y)}\dy + \underline{\varrho}(0)\hat\eta_n(t)\overline{h(0)}\right), \\
    &\hat\psi_n(\cdot,0)=\hat\psi_{0,n}.
\end{aligned}
\end{equation}
This identity, which for now should be understood in the distributional sense with respect to the variable $t$, extends to all $h\in V_d$ by density. Similarly, we choose
\begin{equation}
    \xi(x,y,t) = q(t)\overline{h(y)}\E^{-\I nx}
\end{equation}
in \eqref{weak incompressible}. Since $(\hat{\psi}_x)_n = \I n\hat{\psi}_n$, we obtain, in the distributional sense with respect to $t$, the identity
\begin{equation} \label{incompressible Fourier}
(\p_t+\I n\underline{u})\hat\varrho_n(\cdot,t) =\I n\underline{\varrho}'\hat\psi_n(\cdot,t), \qquad \hat\varrho_n(\cdot,0)=\hat\varrho_{0,n}.
\end{equation}
Finally, using
\begin{equation}
    \zeta(x,t) = q(t)\E^{-\I nx}    
\end{equation}
in \eqref{weak BC}, the derivative $\zeta_x = -\I n\zeta$ yields the distributional identity
\begin{equation} \label{BC Fourier}
    (\p_t+\I n\underline{u})\hat\eta_n(t) = -\I n\hat\psi_n(0,t), \qquad \hat\eta_n(0)=\hat\eta_{0,n}.
\end{equation}
Although we have derived the system of equations \eqref{momentum Fourier}, \eqref{incompressible Fourier} and \eqref{BC Fourier} as distributional identities, the trace inequality and the Riesz representation theorem imply that the combined right sides define a bounded linear operator on $V_d\times L^2(-d,0)\times\C$. Thus, \eqref{momentum Fourier}--\eqref{BC Fourier} is a linear system of ordinary differential equations on $V_d\times L^2(-d,0)\times\C$ with a bounded operator and thus possesses a unique global and continuously differentiable solution for each $n\in\mathbb Z$. Moreover, choosing $h= \hat\psi_n$ in \eqref{momentum Fourier} and taking real parts, then using the density and kinematic equations, we find that
\[
    \frac12\int_{-d}^0\left[\underline{\varrho}\bigl(n^2|\hat \psi_n|^2+|\partial_y\hat \psi_n|^2\bigr)+\frac{g}{-\underline{\varrho}'}|\hat\varrho_n|^2\right]\dy+\frac{g\underline{\varrho}(0)}2|\hat\eta_n|^2
\]
is constant in time.

To recover the solution in physical space, we apply Parseval's identity and the conservation of the energy of each mode.
These show that the Fourier truncations form a Cauchy sequence in the energy norm, uniformly in time. Their limit is therefore a global weak solution, continuous in time in this norm. Since each Fourier mode is uniquely determined by its initial data, the solution is unique, and passing to the limit in the energy identity gives conservation of $\mathcal E_{\rm lin}$.

Finally, the positivity of $\underline{\varrho}$, the strict negativity of $\underline{\varrho}'$ on $[-d,0]$, and the Poincar\'e inequality for $\hat\psi=0$ on $B$ imply
\[
    c_1\|(\hat\psi,\hat\eta,\hat\varrho)\|^2_{\mathbb H} \leq 2\mathcal E_{\rm lin} \leq c_2\|(\hat\psi,\hat\eta,\hat\varrho)\|^2_{\mathbb H}
\]
for constants $c_1,c_2>0$ depending only on $g$, $d$ and $\underline{\varrho}$. Thus, the energy norm is equivalent to the norm $\|\cdot\|_{\mathbb H}$, and conservation of $\mathcal E_{\rm lin}$ yields \eqref{laminar linear stability estimate} with $C=\sqrt{c_2/c_1}$.
\end{proof}

In the following remarks we make a few important comments on Theorem~\ref{linear stability stratified laminar}.

\begin{remark}\label{second variation L}
The energy \eqref{laminar linear energy} can be related to the conserved quantities of Proposition~\ref{prop invariants}. The affine function $\underline{\psi}(y) = \underline{u}(y+d)$ is a stream function associated with $\underline{u}$. For this laminar solution, we choose the density Casimir function $F$ so that
\begin{equation}\label{laminar density Casimir}
F'(\underline{\varrho}(y)) =g(y+d)-\frac{\underline{u}^2}{2},\qquad
F(\underline{\varrho}(0))=\underline{\varrho}(0)\left(gd-\frac{\underline{u}^2}{2}\right).
\end{equation}
Since $\underline{\varrho}'<0$, these conditions uniquely determine $F$ on the range of $\underline{\varrho}$ as
\begin{equation}
    F(x) = \underline{\varrho}(0) \left(gd-\frac{\underline{u}^2}{2}\right)+\int_{\underline{\varrho}(0)}^x \left[g(\underline{\varrho}^{-1}(s)+d)-\frac{\underline{u}^2}{2}\right]\d s,
\end{equation}
and we extend it as a $C^2$ function to an open interval containing this range. Differentiating the first identity in \eqref{laminar density Casimir} with respect to $y$ gives
\begin{equation}\label{F''}
    F''(\underline{\varrho}(y))=\frac{g}{\underline{\varrho}'(y)}<0.
\end{equation}
With this choice of $F$, the laminar solution is a critical point of the conserved functional
\begin{equation} \label{functional laminar}
\begin{aligned}
\mathcal L(\psi,\eta,\varrho)
&=\mathcal E(\psi,\eta,\varrho)-\underline{u}\mathcal M(\psi,\eta,\varrho)-\mathcal F(\psi,\eta,\varrho)\\
&=\iint_{\mathcal R_\eta}\left[\varrho\left(\frac{|\nabla\psi|^2}{2}-\underline{u}\psi_y+g(y+d)\right)-F(\varrho)\right]\dy\dx,
\end{aligned}
\end{equation}
considered for sufficiently smooth admissible states near the laminar solution. At the laminar solution, $\nabla\underline\psi=(0,\underline{u})$, so the contribution from the velocity variation vanishes. The contributions from the density and free-surface variations vanish by the first and second identities in \eqref{laminar density Casimir}, respectively. Evaluated at the laminar solution, the second variation in the direction
$(\hat\psi,\hat\eta,\hat\varrho)$ is
\[
\delta^2\mathcal L
=\iint_{\mathcal R_0}\left[\underline{\varrho}|\nabla\hat\psi|^2-F''(\underline{\varrho})\hat\varrho^2
\right]\dy\dx+g\underline{\varrho}(0)\int_{-\pi}^{\pi}\hat\eta^2\dx=2\mathcal E_{\rm lin}(\hat\psi,\hat\eta,\hat\varrho),
\]
in view of \eqref{F''}, and $\mathcal E_{\rm lin}(\hat\psi,\hat\eta,\hat\varrho)$ is conserved. The functional $\mathcal{L}$ will play a key role in the subsequent discussion of nonlinear stability in Theorem~\ref{nonlinear_stability}.
\end{remark}

\begin{remark}
The assumption that $\underline{\varrho}' < 0$ everywhere is not required for the existence and uniqueness of weak solutions. Indeed, at each Fourier mode we can define the modal energy
\begin{equation}
    \mathcal E_n(t)=a_n(\hat\psi_n(\cdot,t),\hat\psi_n(\cdot,t)) + g\underline{\varrho}(0)|\hat\eta_n(t)|^2+\|\hat\varrho_n(\cdot,t)\|_{L^2(-d,0)}^2;
\end{equation}
differentiating $\mathcal{E}_n(t)$, using \eqref{momentum Fourier}--\eqref{BC Fourier}, and observing that
\begin{equation}
    \|n\hat\psi_n\|_{L^2(-d, 0)}^2 \leq \frac{1}{\min_{[-d,0]}\underline{\varrho}}\,a_n(\hat\psi_n,\hat\psi_n),
\end{equation}
after a short calculation we obtain
\begin{equation}
    \left|\frac{\d}{\d t}\mathcal E_n(t)\right| \leq 2\bigl(g+\|\underline{\varrho}'\|_{L^\infty(-d,0)}\bigr)\|n\hat\psi_n\|_{L^2(-d, 0)}\|\hat\varrho_n\|_{L^2(-d, 0)} \leq C\mathcal E_n(t),
\end{equation}
where $C$ is independent of $n$, and Gr\"onwall's inequality gives
\begin{equation}
    \mathcal{E}_n(t) \leq \mathcal{E}_n(0)\E^{Ct}, \quad 0 \leq t \leq T,
\end{equation}
uniformly in $n$. Therefore, we can apply Parseval's identity to pass to the limit and obtain a global weak solution as in the proof of the theorem. We also point out that although for general initial data in $\mathbb H$ we cannot expect better regularity than our weak solutions, assuming more regularity on the initial data would give rise to strong or even classical solutions, but since this does not impinge on our subsequent analysis, we do not pursue this here.
\end{remark}

\begin{remark}
A slight modification of the proof of Theorem~\ref{linear stability stratified laminar} shows the existence of a unique global weak solution for all initial data in $\mathbb H$ also in the case where $\underline{u}\in C^1([-d,0])$ is not a constant. Indeed, since
\[
\partial_y\big[(\p_t+\I n\underline u)\hat\psi_n\big]=(\p_t+\I n\underline u)\partial_y\hat\psi_n+\I n\underline u'\hat\psi_n,
\]
taking also into account the additional term $\underline{\varrho}\underline{u}'\hat v$ in the first equation of \eqref{linearized stratified laminar equations}, the left hand side of \eqref{momentum Fourier} becomes
\[
a_n((\p_t+\I n\underline u)\hat\psi_n,h)-2\I n\int_{-d}^0\underline{\varrho}\,\underline u'\hat\psi_n\overline{h'}\dy.
\]
For each fixed $n$, we still obtain an ordinary differential equation with a bounded linear operator on $V_d\times L^2(-d,0)\times\mathbb C$, as we did previously. Moreover, using the modal energy of the preceding remark, we obtain
\[
\left|\frac{\d}{\d t}\mathcal E_n(t)\right|\leq \bigl(C+\|\underline u'\|_{L^\infty(-d,0)}\bigr)\mathcal E_n(t),
\]
where $C$ is independent of $n$. By Gr\"onwall's inequality and Parseval's identity, the partial sums of the Fourier series form a Cauchy sequence in $\mathbb H$, uniformly on every bounded time interval, hence we can pass to the limit and obtain a global weak solution in $\mathbb H$.
\end{remark}

A natural question is whether the assumption that $\underline{u}$ is constant in Theorem~\ref{linear stability stratified laminar} can be relaxed. Repeating the preceding calculation retaining the non-zero term $\underline{\varrho}\underline{u}'\hat v$ in the first equation of \eqref{linearized stratified laminar equations}, we obtain
\begin{equation}\label{shear energy}
    \frac{\mathrm d}{\mathrm dt}\mathcal E_{\rm lin} =-\iint_{\mathcal R_0}\underline{\varrho}\,\underline u'\hat u\hat v\dy\dx.
\end{equation}
This integral has no fixed sign, even if $\underline u'$ does. Using $2|\hat u\hat v|\leq\hat u^2+\hat v^2$ and Gr\"onwall's inequality, we obtain
\begin{equation}\label{shear energy bound}
    \mathcal E_{\rm lin}(t) \leq \mathcal E_{\rm lin}(0)\E^{\|\underline u'\|_{L^\infty(-d,0)}t},\quad t\geq0.
\end{equation}
For nonconstant $\underline u$, this bound is not uniform in time. We will show that, in fact, the assumption that $\underline u$ is constant is necessary for linear stability in $L^2$.

\begin{theorem}\label{linear stability laminar}
Suppose that $\underline{\varrho}'(y)<0$ for all $y\in[-d,0]$. Then the laminar solution \eqref{laminar flow}--\eqref{laminar pressure} is linearly stable in $L^2$ if and only if $\underline u$ is constant. More precisely, denoting by $(\hat\psi,\hat\eta,\hat\varrho) \in C([0,\infty),\mathbb H)$ the unique global weak solution of \eqref{linearized stratified laminar equations}--\eqref{linearized stratified laminar boundaries} with initial data $(\hat\psi_0,\hat\eta_0,\hat\varrho_0)\in\mathbb H$, and writing $\mathbb H^* = \mathbb H\setminus\{(0,0,0)\}$, for every $T>0$ we have
\begin{equation}\label{shear energy lower bound}
    \sup_{(\hat\psi_0,\hat\eta_0,\hat\varrho_0)\in\mathbb H^*}\frac{\mathcal E_{\rm lin}(\hat\psi(T),\hat\eta(T),\hat\varrho(T))}{\mathcal E_{\rm lin}(\hat\psi_0,\hat\eta_0,\hat\varrho_0)}\geq\sqrt{1+T^2\|\underline u'\|_{L^\infty(-d,0)}^2}.
\end{equation}
\end{theorem}

\begin{proof}
The sufficiency follows from Theorem~\ref{linear stability stratified laminar}, so we need only prove the necessity. To establish \eqref{shear energy lower bound}, we adapt the idea of the proof of \cite[Proposition~2]{VasVis20} to the more difficult case of the presence of stratification and a free surface. In their study of the linear instability of solutions to the three-dimensional Euler equations, they constructed approximate solutions to the linearized equations by means of a high-frequency perturbation and estimated the difference between these approximate solutions and the solutions of the linearized equations with the same initial data. In this way, the growth of the approximate solutions gives a lower bound for the growth of the solutions of the linearized equations.

We shall proceed in a manner that is similar in spirit. More precisely, we will construct a sequence of perturbations satisfying the incompressibility condition and all the boundary conditions, for which the errors in the two momentum equations and the density equation tend to zero as the frequency tends to infinity. To estimate the difference between these perturbations and the corresponding solutions of the linearized problem, we first consider the following inhomogeneous equations:
\begin{equation}\label{nonhomogeneous shear equations}
\left.
\begin{aligned}
 \underline{\varrho} \big[\hat u_t+\underline{u}\hat u_x+\underline u'\hat v\big]&=-\hat p_x+f_1\\
 \underline{\varrho}\big[\hat v_t+\underline{u}\hat v_x\big] &=-\hat p_y-g\hat\varrho+f_2\\
\hat\varrho_t+\underline{u}\hat\varrho_x +\underline{\varrho}'\hat v &=f_3
\end{aligned}\;
\right\}
\quad\text{in }\mathcal R_0,
\end{equation}
together with the incompressibility condition $\hat u_x+\hat v_y=0$ and the boundary conditions \eqref{linearized stratified laminar boundaries}, where $\underline u$ is evaluated at $y=0$ in the kinematic boundary condition.

Multiplying the first two equations in \eqref{nonhomogeneous shear equations} by $\hat u$ and $\hat v$, respectively, and integrating over $\mathcal R_0$, we obtain
\[
\begin{aligned}
\frac{\mathrm d}{\mathrm dt}\frac12\iint_{\mathcal R_0}\underline{\varrho}(\hat u^2+\hat v^2)\dy\dx={}&-\iint_{\mathcal R_0}\underline{\varrho}\,\underline u'\hat u\hat v\dy\dx-\iint_{\mathcal R_0}(\hat p_x\hat u+\hat p_y\hat v)\dy\dx \\
&-g\iint_{\mathcal R_0}\hat\varrho\hat v\dy\dx+\iint_{\mathcal R_0}(f_1\hat u+f_2\hat v)\dy\dx.
\end{aligned}
\]
Similarly, multiplying the third equation in \eqref{nonhomogeneous shear equations} by $g\hat\varrho/(-\underline{\varrho}')$ and integrating over $\mathcal R_0$ gives
\[
\frac{\mathrm d}{\mathrm dt}\frac12\iint_{\mathcal R_0}\frac{g}{-\underline{\varrho}'}\hat\varrho^2\dy\dx=g\iint_{\mathcal R_0}\hat\varrho\hat v\dy\dx+\iint_{\mathcal R_0}\frac{g}{-\underline{\varrho}'}f_3\hat\varrho\dy\dx.
\]
On the other hand, by the incompressibility condition and the boundary conditions, we have
\[
\iint_{\mathcal R_0}
 (\hat p_x\hat u+\hat p_y\hat v)\dy\dx=g\underline{\varrho}(0)\int_{-\pi}^{\pi}\hat\eta\hat v(x,0,t)\dx=\frac{\mathrm d}{\mathrm dt} \frac{g\underline{\varrho}(0)}{2}\int_{-\pi}^{\pi}\hat\eta^2\dx.
\]
Combining the previous three identities and recalling the definition of $\mathcal E_{\rm lin}$ in \eqref{laminar linear energy}, we find that
\begin{equation}\label{nonhomogeneous shear energy}
\frac{\mathrm d}{\mathrm dt}\mathcal E_{\rm lin}=-\iint_{\mathcal R_0}\underline{\varrho}\,\underline u'\hat u\hat v\dy\dx+\iint_{\mathcal R_0}\bigg(f_1\hat u+f_2\hat v+\frac{g}{-\underline{\varrho}'}f_3\hat\varrho\bigg)\dy\dx.
\end{equation}
Since $\underline{\varrho}>0$ and $\underline{\varrho}'<0$ on $[-d,0]$, an application of the Cauchy--Schwarz inequality gives
\[
\bigg|\iint_{\mathcal R_0}\bigg(f_1\hat u+f_2\hat v+\frac{g}{-\underline{\varrho}'}f_3\hat\varrho\bigg)\dy\dx\bigg|\leq C\mathcal E_{\rm lin}^{1/2}\biggl(\sum_{j=1}^3\|f_j\|_{L^2(\mathcal R_0)}^2\biggr)^{1/2},
\]
where $C>0$ depends only on $g$ and $\underline{\varrho}$. Hence, by Young's inequality, we obtain from \eqref{nonhomogeneous shear energy} that
\[
\frac{\mathrm d}{\mathrm dt}\mathcal E_{\rm lin}\leq C_1\mathcal E_{\rm lin}+C_2\sum_{j=1}^3\|f_j\|_{L^2(\mathcal R_0)}^2,
\]
for some constants $C_1,C_2>0$ independent of the perturbations and $f_j$, $j=1,2,3$. Thus, for every $T>0$, Gr\"onwall's inequality yields
\begin{equation}\label{shear energy estimate}
\sup_{0\leq t\leq T}\mathcal E_{\rm lin}(t)\leq C_T\biggl[\mathcal E_{\rm lin}(0) +\sum_{j=1}^3\int_0^T\|f_j(t)\|_{L^2(\mathcal R_0)}^2\d t\biggr],
\end{equation}
where $C_T>0$ depends only on $T$, $g$, $d$, $\underline u$ and $\underline{\varrho}$.

In particular, if the initial perturbation vanishes, then \eqref{shear energy estimate} shows that the energy of the solution on $[0,T]$ can be estimated entirely in terms of $f_1,f_2$ and $f_3$. We will apply this estimate to the difference between the approximate solutions constructed below and the solutions of the linearized problem with the same initial data.

We now turn to the construction of the approximate solutions. The growth of perturbations in stratified laminar flows was studied in \cite{FarIoa93}, where a lower bound for the maximum energy growth of plane wave perturbations was obtained in the case of constant shear and uniform stratification. For a general laminar flow with stratification, the idea is to make use of the fact that, in a sufficiently small neighborhood of any given depth $y_0\in(-d,0)$, the horizontal velocity can be approximated by
\[
\underline u(y_0)+\underline u'(y_0)(y-y_0).
\]
It is therefore natural to consider perturbations supported in a neighborhood of $y_0$ which becomes arbitrarily small as the frequency tends to infinity. Fix $T>0$ and $y_0\in(-d,0)$. For simplicity, write
\[
 s=\underline u'(y_0),\qquad r=\underline{\varrho}(y_0),\qquad r_1=\underline{\varrho}'(y_0)
\]
and set
\[
\theta(x,y,t)=x+(T-t)\underline u(y), \qquad b(t)=(T-t)s.
\]
Observe that
\begin{equation}\label{shear phase} 
\theta_t+\underline{u}\theta_x=0,\qquad \theta_y=(T-t)\underline u'(y).
\end{equation}
Let $\chi\in C_c^\infty(-1,1)$ be a compactly supported real-valued function
such that
\[
 \int_{-1}^1\chi^2(y)\dy=1
\]
and, for each positive integer $n$, set
\[
 \chi_n(y)=n^{1/4}\chi\big(\sqrt n(y-y_0)\big).
\]
For sufficiently large $n$, the support of $\chi_n$ is contained in $(-d,0)$ and
\begin{equation}\label{shear cutoff}
\|\chi_n\|_{L^2(-d,0)}=1,\qquad \frac1n\|\chi_n'\|_{L^2(-d,0)}=\frac1{\sqrt n}\|\chi'\|_{L^2(-1,1)}.
\end{equation}

We now consider the functions
\begin{equation}\label{shear perturbations}
\begin{aligned}
\hat\psi^{(n)}(x,y,t)&=-\frac1n\chi_n(y)\alpha(t)\sin(n\theta),\\
\hat\varrho^{(n)}(x,y,t) &=\chi_n(y)\beta(t)\cos(n\theta),\\
\hat p^{(n)}(x,y,t) &=\frac1n\chi_n(y)\gamma(t)\sin(n\theta),\\
\hat\eta^{(n)}(x,t)&=0,
\end{aligned}
\end{equation}
where $\alpha$, $\beta$ and $\gamma$ are real-valued functions of $t$ to be determined. We wish to choose these functions in such a way that the right hand sides of \eqref{nonhomogeneous shear equations} corresponding to $f_1,f_2$ and $f_3$ tend to zero in $L^2(\mathcal R_0)$ as $n\to\infty$, uniformly for $t\in[0,T]$.

By the definition of the stream function, we have
\begin{equation}\label{shear velocity perturbations}
\begin{aligned}
\hat u^{(n)}&=\hat\psi_y^{(n)}=-\chi_n\theta_y\alpha\cos(n\theta)-\frac1n\chi_n'\alpha\sin(n\theta),\\
 \hat v^{(n)} &=-\hat\psi_x^{(n)}=\chi_n\alpha\cos(n\theta).
\end{aligned}
\end{equation}
Clearly, these functions satisfy the incompressibility condition. Moreover, since $\hat\eta^{(n)}=0$ and the support of $\chi_n$ is contained in $(-d,0)$ for sufficiently large $n$, all the boundary conditions in \eqref{linearized stratified laminar boundaries} are satisfied.

We now substitute \eqref{shear perturbations} and \eqref{shear velocity perturbations} into \eqref{nonhomogeneous shear equations}. First, observe that, in view of \eqref{shear phase},
\[
\begin{aligned}
\big[\partial_t+\underline{u}\partial_x\big] \sin(n\theta)&=n\cos(n\theta)\big[\theta_t+\underline{u}\theta_x\big]=0,\\
\big[\partial_t+\underline{u}\partial_x\big]\cos(n\theta)&=-n\sin(n\theta)\big[\theta_t+\underline{u}\theta_x\big]=0.
\end{aligned}
\]
Moreover, since $\theta_y=(T-t)\underline u'(y)$, we have
\[
\big[\partial_t+\underline{u}\partial_x\big]\theta_y=-\underline u'(y).
\]
Hence, from \eqref{shear velocity perturbations}, we obtain
\[
\begin{aligned}
\hat u_t^{(n)}+\underline{u}\hat u_x^{(n)}&=\chi_n(\underline u'\alpha-\theta_y\alpha')\cos(n\theta)-\frac1n\chi_n'\alpha'\sin(n\theta),\\
\hat v_t^{(n)}+\underline{u}\hat v_x^{(n)}&=\chi_n\alpha'\cos(n\theta).
\end{aligned}
\]
Similarly, we find that
\[
\begin{aligned}
\hat\varrho_t^{(n)}+\underline{u}\hat\varrho_x^{(n)}&=\chi_n\beta'\cos(n\theta),\\
\hat p_x^{(n)}&=\chi_n\gamma\cos(n\theta),\\
\hat p_y^{(n)}&=\chi_n\theta_y\gamma\cos(n\theta) +\frac1n\chi_n'\gamma\sin(n\theta).
\end{aligned}
\]
Substituting the previous identities into \eqref{nonhomogeneous shear equations} yields \begin{equation}\label{shear error}
\begin{aligned}
f_1^{(n)}&=\underline{\varrho}\big[\hat u_t^{(n)}+\underline{u}\hat u_x^{(n)}+\underline u'\hat v^{(n)}\big]+\hat p_x^{(n)}\\
&=\chi_n\big[\underline{\varrho}(2\underline u'\alpha-\theta_y\alpha')+\gamma\big]\cos(n\theta)-\frac1n\underline{\varrho}\chi_n'\alpha'\sin(n\theta),\\[1ex]
f_2^{(n)}&=\underline{\varrho}\big[\hat v_t^{(n)}+\underline{u}\hat v_x^{(n)}\big]+\hat p_y^{(n)}+g\hat\varrho^{(n)}\\
&=\chi_n\big[\underline{\varrho}\alpha' +\theta_y\gamma+g\beta\big]\cos(n\theta) +\frac1n\chi_n'\gamma\sin(n\theta),\\[1ex]
f_3^{(n)}&=\hat\varrho_t^{(n)}+\underline{u}\hat\varrho_x^{(n)}+\underline{\varrho}'\hat v^{(n)}=\chi_n\big[\beta'+\underline{\varrho}'\alpha\big]\cos(n\theta).
\end{aligned}
\end{equation}

By \eqref{shear cutoff}, the terms involving $\chi_n'/n$ in \eqref{shear error} tend to zero in $L^2(\mathcal R_0)$ as $n\to\infty$, provided that $\alpha'$ and $\gamma$ are bounded on $[0,T]$. On the other hand, since the support of $\chi_n$ shrinks to $y_0$ as $n\to\infty$, it suffices to choose $\alpha$, $\beta$ and $\gamma$ such that the expressions in square brackets multiplying $\chi_n\cos(n\theta)$ in \eqref{shear error} vanish at $y=y_0$ for all $t\in[0,T]$.

Recalling that
\[
\underline u'(y_0)=s,\qquad\underline{\varrho}(y_0)=r,\qquad\underline{\varrho}'(y_0)=r_1,\qquad \theta_y(x,y_0,t)=b(t),
\]
we thus require
\begin{equation}\label{shear amplitude system}
\left\{
\begin{aligned}
r(2s\alpha-b\alpha')+\gamma&=0,\\
r\alpha'+b\gamma+g\beta&=0,\\
\beta'+r_1\alpha&=0.
\end{aligned}
\right.
\end{equation}
The first equation in \eqref{shear amplitude system} gives
\begin{equation}\label{shear pressure amplitude}
\gamma=r(b\alpha'-2s\alpha).
\end{equation}
Substituting \eqref{shear pressure amplitude} into the second equation in \eqref{shear amplitude system}, we obtain
\[
r\alpha'+rb(b\alpha'-2s\alpha)+g\beta=0,
\]
or equivalently,
\[
(1+b^2)\alpha'=2bs\alpha-\frac gr\beta.
\]
Together with the third equation in \eqref{shear amplitude system}, this yields the following system of ordinary differential equations:
\begin{equation}\label{shear amplitude}
\left\{
\begin{aligned}
(1+b^2)\alpha'&=2bs\alpha-\frac gr\beta,\\
\beta'&=-r_1\alpha.
\end{aligned}
\right.
\end{equation}
Since $b(t)=(T-t)s$, the system \eqref{shear amplitude} is a linear system with smooth coefficients and thus admits a unique solution on $[0,T]$ for any given initial values of $\alpha$ and $\beta$, which we shall specify later. In particular, $\alpha$, $\alpha'$, $\beta$ and $\gamma$ are bounded on $[0,T]$. We now show that $f_j^{(n)}\to0$ in $L^2(\mathcal R_0)$, $j=1,2,3$, uniformly for $t\in[0,T]$. Indeed, by \eqref{shear error} and
\eqref{shear amplitude system}, we have
\[
\begin{aligned}
f_1^{(n)}
={}&\chi_n\big[2(\underline{\varrho}\,\underline u'-rs)\alpha-(\underline{\varrho}\theta_y-rb)\alpha'\big]\cos(n\theta)-\frac1n\underline{\varrho}\chi_n'\alpha'\sin(n\theta),\\
f_2^{(n)}
={}&\chi_n\big[(\underline{\varrho}-r)\alpha'+(\theta_y-b)\gamma\big]\cos(n\theta)+\frac1n\chi_n'\gamma\sin(n\theta),\\
f_3^{(n)}
={}&\chi_n(\underline{\varrho}'-r_1)\alpha\cos(n\theta).
\end{aligned}
\]
Since the support of $\chi_n$ is contained in
\[
\left(y_0-\frac1{\sqrt n},y_0+\frac1{\sqrt n}\right)
\]
and
\[
\theta_y-b=(T-t)(\underline u'(y)-s),
\]
it follows from \eqref{shear cutoff} that
\[
\begin{aligned}
    \sum_{j=1}^3\|f_j^{(n)}(t)\|_{L^2(\mathcal R_0)}\leq C_T\bigg[\sup_{|y-y_0|\leq1/\sqrt n}\big(|\underline u'(y)-s|+|\underline{\varrho}(y)-r|+|\underline{\varrho}'(y)-r_1|\big)+\frac1{\sqrt n}\bigg],
\end{aligned}
\]
where $C_T>0$ is independent of $n$ and $t\in[0,T]$. By the continuity of $\underline u'$, $\underline{\varrho}$ and $\underline{\varrho}'$, we conclude that
\begin{equation}\label{shear error convergence}
\sup_{0\leq t\leq T}\|f_j^{(n)}(t)\|_{L^2(\mathcal R_0)}\longrightarrow0\qquad\text{as }n\to\infty,\quad j=1,2,3.
\end{equation}

Let $(\hat\psi_n^*,\hat\eta_n^*,\hat\varrho_n^*)$ be the solution of the linearized problem with initial data given by \eqref{shear perturbations} at $t=0$. Applying \eqref{shear energy estimate} to the difference between these two sets of functions, and using \eqref{shear error convergence}, we find that
\[
\sup_{0\leq t\leq T}\mathcal E_{\rm lin}\big( \hat\psi_n^*-\hat\psi^{(n)},\hat\eta_n^*-\hat\eta^{(n)},\hat\varrho_n^*-\hat\varrho^{(n)}\big)\longrightarrow0
\]
as $n\to\infty$.
On the other hand, integrating over a period gives
\[
2\mathcal E_{\rm lin}(\hat\psi^{(n)},\hat\eta^{(n)},\hat\varrho^{(n)})=\pi\int_{-d}^0\chi_n^2\left[\underline{\varrho}(1+\theta_y^2)\alpha^2+\frac{g}{-\underline{\varrho}'}\beta^2\right]\dy+\frac{\pi\alpha^2}{n^2}\int_{-d}^0\underline{\varrho}(\chi_n')^2\dy.
\]
Consequently, by \eqref{shear cutoff}, for each $t\in[0,T]$ we have
\begin{equation}\label{shear energy limit}
\lim_{n\to\infty}2\mathcal E_{\rm lin}(\hat\psi_n^*(t),\hat\eta_n^*(t),\hat\varrho_n^*(t))=\pi\left[r(1+b^2)\alpha^2+\frac{g}{-r_1}\beta^2\right].
\end{equation}

It remains to choose the initial values of $\alpha$ and $\beta$ in such a way that the energy of the corresponding perturbations at time $T$ is sufficiently large compared with their initial energy. To this end, in view of \eqref{shear energy limit}, we set
\[
X(t)=\sqrt{r(1+b^2)}\,\alpha(t),\qquad Y(t)=\sqrt{\frac{g}{-r_1}}\,\beta(t),
\]
so that
\begin{equation}\label{shear transformed energy}
\lim_{n\to\infty} 2\mathcal E_{\rm lin}(\hat\psi_n^*(t),\hat\eta_n^*(t),\hat\varrho_n^*(t))=\pi\big[X(t)^2+Y(t)^2\big].
\end{equation}
Thus, it suffices to investigate the growth of $X(t)^2+Y(t)^2$ on $[0,T]$.

Differentiating $X$ with respect to $t$ and making use of \eqref{shear amplitude} and the fact that $b'=-s$, we obtain
\[
\begin{aligned}
X'&=\sqrt{r(1+b^2)}\,\alpha'-\frac{\sqrt r\,bs}{\sqrt{1+b^2}}\alpha=\frac{\sqrt r}{\sqrt{1+b^2}}\left(2bs\alpha-\frac gr\beta\right)-\frac{\sqrt r\,bs}{\sqrt{1+b^2}}\alpha\\
&=\frac{\sqrt r\,bs}{\sqrt{1+b^2}}\alpha-\frac{g}{\sqrt{r(1+b^2)}}\beta=\frac{bs}{1+b^2}X -\sqrt{\frac{-gr_1}{r(1+b^2)}}Y.
\end{aligned}
\]
Similarly, we have
\[
Y'=\sqrt{\frac{g}{-r_1}}\,\beta'=\sqrt{-gr_1}\,\alpha=\sqrt{\frac{-gr_1}{r(1+b^2)}}X.
\]
Hence \eqref{shear amplitude} is equivalent to
\begin{equation}\label{shear transformed system}
 \left\{
\begin{aligned}
 X'&=\frac{bs}{1+b^2}X
 -\sqrt{\frac{-gr_1}{r(1+b^2)}}Y,\\
Y'&=\sqrt{\frac{-gr_1}{r(1+b^2)}}X.
\end{aligned}
\right.
\end{equation}

We now use an argument similar to that in \cite[Appendix~A]{FarIoa93}. Let $M(t)$ be the fundamental matrix of \eqref{shear transformed system} with $M(0)=I_2$, that is,
\[
    M'(t)=
    \begin{pmatrix}
        \displaystyle\frac{bs}{1+b^2}
        &-\displaystyle\sqrt{\frac{-gr_1}{r(1+b^2)}}\\[2ex]
        \displaystyle\sqrt{\frac{-gr_1}{r(1+b^2)}}
        &0
    \end{pmatrix}M(t).
\]
Then, for any given initial values $X(0)$ and $Y(0)$, the solution of \eqref{shear transformed system} is given by
\begin{equation}\label{shear fundamental solution}
    \begin{pmatrix}
        X(t)\\ Y(t)
    \end{pmatrix}
    =M(t)
    \begin{pmatrix}
        X(0)\\ Y(0)
    \end{pmatrix}.
\end{equation}
Since the trace of the coefficient matrix in \eqref{shear transformed system} is $bs/(1+b^2)$, Liouville's formula gives
\[
\det M(t)=\det M(0)\exp\left(\int_0^t\frac{b(\tau)s}{1+b(\tau)^2}\d\tau\right).
\]
On the other hand, recalling that $b(t)=(T-t)s$, we have
\[
\frac{\mathrm d}{\mathrm dt}\log\big(1+b(t)^2\big)=\frac{2b(t)b'(t)}{1+b(t)^2}=-\frac{2b(t)s}{1+b(t)^2}.
\]
Therefore, since $b(0)=Ts$ and $b(T)=0$, we obtain
\begin{equation}\label{shear determinant}
\begin{aligned}
    \det M(T)&=\exp\left(\int_0^T\frac{b(t)s}{1+b(t)^2}\d t\right)=\exp\left(-\frac12\log\big(1+b(t)^2\big)\bigg|_{t=0}^{t=T}\right)\\
    &=\sqrt{\frac{1+b(0)^2}{1+b(T)^2}}=\sqrt{1+T^2s^2}.
\end{aligned}
\end{equation}

To see how \eqref{shear determinant} provides a lower bound for the growth of the energy, we observe that \eqref{shear fundamental solution} implies
\[
X(T)^2+Y(T)^2=
\begin{pmatrix}
X(0)&Y(0)
\end{pmatrix}
M(T)^{\rm T}M(T)
\begin{pmatrix}
X(0)\\ Y(0)
\end{pmatrix}.
\]
Since $M(T)$ is invertible, the matrix $M(T)^{\rm T}M(T)$ is symmetric and positive definite. Denoting its two eigenvalues by $\lambda_1\geq\lambda_2>0$, we find, in view of \eqref{shear determinant}, that
\[
\lambda_1^2\geq\lambda_1\lambda_2=\det\big(M(T)^{\rm T}M(T)\big)=(\det M(T))^2=1+T^2s^2.
\]
In particular,
\[
 \lambda_1\geq\sqrt{1+T^2s^2}.
\]
We now choose $(X(0),Y(0))^{\rm T}$ to be a unit eigenvector of $M(T)^{\rm T}M(T)$ corresponding to $\lambda_1$. This determines the initial values of $\alpha$ and $\beta$ through
\[
\alpha(0)=\frac{X(0)}{\sqrt{r(1+T^2s^2)}},\qquad \beta(0)=\sqrt{\frac{-r_1}{g}}Y(0).
\]
With this choice of initial values, we have
\begin{equation}\label{shear amplitude growth}
X(T)^2+Y(T)^2=\lambda_1\big[X(0)^2+Y(0)^2\big]\geq\sqrt{1+T^2s^2}\big[X(0)^2+Y(0)^2\big].
\end{equation}

We are now in a position to prove \eqref{shear energy lower bound}. Indeed, it follows from \eqref{shear transformed energy} and \eqref{shear amplitude growth} that
\[
    \lim_{n\to\infty}
    \frac{\mathcal E_{\rm lin}(\hat\psi_n^*(T),\hat\eta_n^*(T),\hat\varrho_n^*(T))}{\mathcal E_{\rm lin}(\hat\psi_n^*(0),\hat\eta_n^*(0),\hat\varrho_n^*(0))}=\frac{X(T)^2+Y(T)^2}{X(0)^2+Y(0)^2}\geq\sqrt{1+T^2s^2}=\sqrt{1+T^2|\underline u'(y_0)|^2}.
\]
Since the initial perturbations given by \eqref{shear perturbations} belong to $\mathbb H$, we obtain
\[
    \sup_{(\hat\psi_0,\hat\eta_0,\hat\varrho_0)\in\mathbb H^*}\frac{\mathcal E_{\rm lin}(\hat\psi(T),\hat\eta(T),\hat\varrho(T))}{\mathcal E_{\rm lin}(\hat\psi_0,\hat\eta_0,\hat\varrho_0)}\geq\sqrt{1+T^2|\underline u'(y_0)|^2}.
\]
Taking the supremum over all $y_0\in(-d,0)$, we conclude that
\[
    \sup_{(\hat\psi_0,\hat\eta_0,\hat\varrho_0)\in\mathbb H^*}\frac{\mathcal E_{\rm lin}(\hat\psi(T),\hat\eta(T),\hat\varrho(T))}{\mathcal E_{\rm lin}(\hat\psi_0,\hat\eta_0,\hat\varrho_0)}\geq\sqrt{1+T^2\|\underline u'\|_{L^\infty(-d,0)}^2},
\]
which proves \eqref{shear energy lower bound}.
Finally, suppose that $\underline u$ is nonconstant. Then $\|\underline u'\|_{L^\infty(-d,0)}>0$ and hence
\[
\sup_{T\geq0}\,\sup_{(\hat\psi_0,\hat\eta_0,\hat\varrho_0)\in\mathbb H^*}\frac{\mathcal E_{\rm lin}(\hat\psi(T),\hat\eta(T),\hat\varrho(T))}{\mathcal E_{\rm lin}(\hat\psi_0,\hat\eta_0,\hat\varrho_0)} =\infty.
\]
On the other hand, since the energy norm is equivalent to the norm in $\mathbb H$, linear stability would imply the existence of a constant $C>0$, independent of $T$ and of the initial perturbations, such that
\[
\mathcal E_{\rm lin}(T)\leq C\mathcal E_{\rm lin}(0)\qquad\text{for all }T\geq0,
\]
a contradiction. This completes the proof.
\end{proof}

\subsection{Nonlinear stability of constant laminar solutions} \label{sec nonlinear stability}

In the previous subsection we showed that the laminar solution \eqref{laminar flow}--\eqref{laminar pressure} with $\underline{\varrho}'<0$ is linearly stable in $L^2$ if and only if its velocity is constant. A natural question is whether the linear stability for the constant laminar flow can be improved to nonlinear stability. Remarkably, the answer is positive, as we show next. As we pointed out in Remark~\ref{second variation L}, we obtained the linear stability using the second variation of the functional $\mathcal L$ defined in \eqref{functional laminar}. The strategy is now to consider the difference $\mathcal L-\mathcal L_{\rm lam}$, where $\mathcal L_{\rm lam}$ denotes the value of $\mathcal L$ at the laminar solution. To compare the densities where the free surface rises above $y=0$, we set $\underline{\varrho}(y)=\underline{\varrho}(0)$ for $y>0$. We can then inspect the conserved difference $\mathcal L-\mathcal L_{\rm lam}$ to obtain the following result for the nonlinear stability. However, before we formulate the theorem, an important remark is required:

\begin{remark}
The well-posedness of the initial value problem for the full two-dimensional incompressible and stratified Euler equations with a free surface is a very difficult problem, which is, to a large extent, still open. To the best of our knowledge, there are no results for the global well-posedness (not even for small initial data), but only some sparse results concerning the local well-posedness. For the local existence and uniqueness in a horizontally unbounded fluid layer, we refer to \cite{Fra25} and the references therein. With this \emph{caveat}, our next result should be viewed as ``conditional" nonlinear stability: it holds only for as long as the solution exists.
\end{remark}

\begin{theorem}\label{nonlinear_stability}
Suppose that $\underline{u}\in\R$ is constant and $\underline{\varrho}'(y) < 0$ for all $y\in[-d,0]$. Let $(u,v,\eta,\varrho,p)$ be a solution to \eqref{uv-1}--\eqref{imp} with maximal time of existence $T\in (0,\infty]$. Fix $0<\varrho_{\min}<\varrho_{\max}$ such that
\begin{equation} \label{density bounds}
\begin{aligned}
    \varrho_{\min}\leq\underline{\varrho}(y)&\leq\varrho_{\max}&&\text{for } -d\leq y\leq0,\\
    \varrho_{\min}\leq\varrho(x,y,0)&\leq\varrho_{\max}&&\text{for } (x,y)\in\overline{\mathcal R}_{\eta}(0).
\end{aligned}
\end{equation}
Denote
\begin{equation}
    \underline{\varrho}'_{\min} \coloneqq \min_{y\in[-d,0]}(-\underline{\varrho}'(y)) > 0 \quad \text{and} \quad \underline{\varrho}'_{\max} \coloneqq \max_{y\in[-d,0]}(-\underline{\varrho}'(y)) > 0.
\end{equation}
Moreover, for $t\in [0,T)$ let
\begin{equation}
\begin{aligned}
    \mathcal{D}(t) &\coloneqq \iint_{\mathcal R_\eta}\biggl\{\varrho_{\min}\bigl[(u(x,y,t)-\underline{u})^2+v(x,y,t)^2\bigr]+\frac{g}{\underline{\varrho}'_{\max}}\bigl(\varrho(x,y,t)-\underline{\varrho}(y)\bigr)^2\biggr\}\d y\dx \\
    &\quad+g\varrho_{\min}\int_{-\pi}^{\pi}\eta(x,t)^2\dx.
\end{aligned}
\end{equation}
Then
\begin{equation}
    \mathcal{D}(t) \leq C\mathcal{D}(0),
\end{equation}
where
\begin{equation} \label{constant C}
    C = \max\left\{\frac{\varrho_{\max}}{\varrho_{\min}}, \, \frac{\underline{\varrho}'_{\max}}{\underline{\varrho}'_{\min}}\right\} > 1.
\end{equation}
This estimate holds for as long as the solution remains smooth and the free surface remains a graph above the bed.
\end{theorem}

\begin{proof}
Let $F$ be as in \eqref{laminar density Casimir}; we extend it to a $C^2$-function on $\R$ in such a way that $F''$ is constant on each side of the interval $[\underline{\varrho}(0),\underline{\varrho}(-d)]$, with its value equal to that at the respective endpoint. By \eqref{F''}, $-F''$ is bounded above and away from zero, and Taylor's formula gives
\begin{equation}\label{nonlinear_bound}
\frac{g}{2\underline{\varrho}'_{\max}}(r-s)^2\leq F(s)+F'(s)(r-s)-F(r)\leq\frac{g}{2\underline{\varrho}'_{\min}}(r-s)^2,\qquad r,s\in \R.
\end{equation}
Let $\psi$ be a stream function for $u$ and $v$ (that is, $\psi_y = u$ and $\psi_x = -v$) and $\underline{\psi}(y) = \underline{u}(y+d)$ for $y\in[-d,\infty)$.
Completing the square in the velocity in the functional $\mathcal{L}$ defined in \eqref{functional laminar} gives
\[
\mathcal L(\psi,\eta,\varrho)=\iint_{\mathcal R_\eta}\left\{\frac{\varrho}{2}|\nabla(\psi-\underline{\psi})|^2+\biggl[g(y+d)-\frac{\underline{u}^2}{2}\biggr]\varrho-F(\varrho)\right\}\d y\dx.
\]
Note that
\begin{equation}
\begin{aligned}
    \mathcal{L}(\underline{\psi},0,\underline{\varrho}) &= \iint_{\mathcal R_0}\left\{\biggl[g(y+d)-\frac{\underline{u}^2}{2}\biggr]\underline{\varrho}(y)-F(\underline{\varrho}(y))\right\}\d y\dx \\
    &= \biggl(\iint_{\mathcal R_\eta} - \iint_{\mathcal R_\eta\setminus\mathcal{R}_0} + \iint_{\mathcal R_0 \setminus\mathcal{R}_\eta}\biggr)\left\{\biggl[g(y+d)-\frac{\underline{u}^2}{2}\biggr]\underline{\varrho}(y)-F(\underline{\varrho}(y))\right\}\d y\dx,
\end{aligned}
\end{equation}
since $\mathcal{R}_0 = (\mathcal{R}_\eta\setminus(\mathcal R_\eta\setminus\mathcal{R}_0))\cup(\mathcal R_0 \setminus\mathcal{R}_\eta)$ with disjoint union. For $y>0$ we have defined $\underline{\varrho}(y) = \underline{\varrho}(0)$, hence, in view of the second equation in \eqref{laminar density Casimir}, we have
\begin{equation}
    \biggl[g(y+d)-\frac{\underline{u}^2}{2}\biggr]\underline{\varrho}(y)-F(\underline{\varrho}(y)) = \underline{\varrho}(0)gy, \qquad y > 0,
\end{equation}
and thus
\begin{equation} \label{positive eta}
\begin{aligned}
    \iint_{\mathcal R_\eta\setminus\mathcal{R}_0}\left\{\biggl[g(y+d)-\frac{\underline{u}^2}{2}\biggr]\underline{\varrho}(y)-F(\underline{\varrho}(y))\right\}\d y\dx &= g\underline{\varrho}(0)\underset{\{(x,y)\, :\, 0 \leq y < \eta(x,t)\}}{\iint}y\dy\dx \\
    &= \frac{g\underline{\varrho}(0)}{2}\underset{\{x\in[-\pi,\pi]\,:\,\eta(x,t) \ge 0\}}{\int}\eta(x,t)^2\dx.
\end{aligned}
\end{equation}
By \eqref{laminar density Casimir}, for $-d\leq y\leq0$,
\[
\left[g(y+d)-\frac{\underline{u}^2}{2}\right]\underline{\varrho}(y)-F(\underline{\varrho}(y))=p_{\rm atm}-\underline{p}(y) = -\int_y^0 g\underline{\varrho}(s)\ds,
\]
since both the left and the right side vanish at $y=0$ and have derivative $g\underline{\varrho}(y)$; therefore,
\begin{equation}
    \iint_{\mathcal R_0 \setminus\mathcal{R}_\eta}\left\{\biggl[g(y+d)-\frac{\underline{u}^2}{2}\biggr]\underline{\varrho}(y)-F(\underline{\varrho}(y))\right\}\d y\dx = -\underset{\{(x,y)\,:\,\eta(x,t) < y < 0\}}{\iint}\int_y^0 g\underline{\varrho}(s)\ds\dy\dx.
\end{equation}
Since $\underline{\varrho}(0) \leq \underline{\varrho}(s) \leq \underline{\varrho}(-d)$ for all $s\in[-d,0]$, we have
\begin{equation} \label{negative eta}
    \frac{g\underline{\varrho}(0)}{2}\underset{\{x\,:\,\eta(x,t) < 0\}}{\int}\eta^2\dx \leq \underset{\{(x,y)\,:\,\eta(x,t) < y < 0\}}{\iint}\int_y^0 g\underline{\varrho}(s)\ds\dy\dx \leq \frac{g\underline{\varrho}(-d)}{2}\underset{\{x\,:\,\eta(x,t) < 0\}}{\int}\eta^2\dx.
\end{equation}
By \eqref{density} and \eqref{density bounds}, $\varrho_{\min}\leq\varrho\leq\varrho_{\max}$ throughout $\mathcal{R}_{\eta}$ for all $t\in[0, T)$. For $\eta(x,t)>0$, we have
\[
    \frac{g\underline{\varrho}(0)}{2}\eta(x,t)^2+g\int_0^{\eta(x,t)}y\bigl(\varrho(x,y,t)-\underline{\varrho}(0)\bigr)\dy=g\int_0^{\eta(x,t)}y\varrho(x,y,t)\dy.
\]
Combining \eqref{positive eta} and \eqref{negative eta} with this identity, we find
\begin{equation} \label{bound eta}
\begin{aligned}
    \frac{g\varrho_{\min}}{2}\int_{-\pi}^\pi\eta^2\dx &\leq \biggl(\iint_{\mathcal R_\eta\setminus\mathcal{R}_0} - \iint_{\mathcal R_0 \setminus\mathcal{R}_\eta}\biggr)\left\{\biggl[g(y+d)-\frac{\underline{u}^2}{2}\biggr]\underline{\varrho}(y)-F(\underline{\varrho}(y))\right\}\d y\dx \\
     &\quad +g\iint_{\mathcal R_\eta\setminus\mathcal R_0}y\bigl(\varrho-\underline{\varrho}(0)\bigr)\dy\dx\\
    &\leq \frac{g\varrho_{\max}}{2}\int_{-\pi}^\pi\eta^2\dx.
\end{aligned}
\end{equation}
Furthermore, observe that, due to the first equation in \eqref{laminar density Casimir} and the constant extension of $\underline{\varrho}$ to $y>0$,
\[
    g(y+d)-\frac{\underline{u}^2}{2}-F'(\underline{\varrho}(y)) =
    \begin{cases}
    0, & -d\leq y\leq0,\\
    gy, & y>0.
    \end{cases}
\]
Hence
\begin{equation} \label{integral difference}
\begin{aligned}
    &\iint_{\mathcal R_\eta}\left\{\biggl[g(y+d)-\frac{\underline{u}^2}{2}\biggr]\varrho-F(\varrho)\right\}\d y\dx - \iint_{\mathcal R_\eta}\left\{\biggl[g(y+d)-\frac{\underline{u}^2}{2}\biggr]\underline{\varrho}-F(\underline{\varrho})\right\}\d y\dx \\
    &= \iint_{\mathcal{R}_\eta}\bigl\{F(\underline{\varrho}) + F'(\underline{\varrho})(\varrho-\underline{\varrho}) - F(\varrho)\bigr\}\dy\dx\\
    &\quad+g\iint_{\mathcal R_\eta\setminus\mathcal{R}_0}y\bigl(\varrho-\underline{\varrho}(0)\bigr)\dy\dx.
\end{aligned}
\end{equation}
Using \eqref{integral difference}, the bounds \eqref{nonlinear_bound} and \eqref{bound eta}, the invariance of $\mathcal{L}$ along solutions, and the fact that, as a consequence of \eqref{density}, $\varrho_{\min}\leq\varrho\leq\varrho_{\max}$ at all times, it follows
\begin{equation}
\begin{aligned}
    \mathcal{D}(t) &\leq 2\bigl[\mathcal{L}(\psi(t),\eta(t),\varrho(t)) - \mathcal{L}(\underline{\psi},0,\underline{\varrho})\bigr] \\
    &= 2\bigl[\mathcal{L}(\psi(0),\eta(0),\varrho(0)) - \mathcal{L}(\underline{\psi},0,\underline{\varrho}) \bigr]\\
    &\leq \iint_{\mathcal R_\eta(0)}\biggl\{\varrho_{\max}\bigl[(u(x,y,0)-\underline{u})^2+v(x,y,0)^2\bigr]+\frac{g}{\underline{\varrho}'_{\min}}\bigl(\varrho(x,y,0)-\underline{\varrho}(y)\bigr)^2\biggr\}\d y\dx \\
    &\quad+g\varrho_{\max}\int_{-\pi}^{\pi}\eta(x,0)^2\dx \\
    &\leq C\mathcal{D}(0),
\end{aligned}
\end{equation}
where $C$ is as in \eqref{constant C}.
\end{proof}

Note that, in the limit of constant density ($\varrho = \underline{\varrho}\equiv 1$), the density perturbation term is absent and the same argument gives the result of Proposition~\ref{stability constant density}.

\begin{remark} \label{scaling}
As we mentioned at the beginning of the paper, a simple scaling allows us to consider flows that have period $2\pi$ in the $x$ variable. This scaling also identifies the depth parameter associated with the shallow water regime. Suppose that the functions $\tilde{u},\tilde{v},\tilde{\eta},\tilde{p},\tilde{\varrho}$ are $L$-periodic in the $\tilde x$ variable and solve the Euler equations
\[
\left.
\begin{aligned}
    \tilde{\varrho}(\tilde u_{\tilde t} + \tilde{u}\tilde{u}_{\tilde x}+\tilde{v}\tilde{u}_{\tilde y})&=-\tilde{p}_{\tilde x} \\
    \tilde{\varrho}(\tilde v_{\tilde t} + \tilde{u}\tilde{v}_{\tilde x}+\tilde{v}\tilde{v}_{\tilde y})&=-\tilde{p}_{\tilde y}-\tilde{\varrho}g \\
    \tilde{u}_{\tilde x}+\tilde{v}_{\tilde y}&=0 \\
    \tilde\varrho_{\tilde t} + \tilde{u}\tilde{\varrho}_{\tilde x}+\tilde{v}\tilde{\varrho}_{\tilde y}&=0
\end{aligned}\;
\right\}
\quad\text{in }\{-\tilde{d}<\tilde y<\tilde{\eta}(\tilde x, \tilde t)\},
\]
where $\tilde{d}>0$ is the depth, chosen so that $\tilde{\eta}$ has zero average over a period, subject to the boundary conditions
\[
\begin{aligned}
\tilde{p}=p_{\rm atm} &\quad &&\text{on }\{\tilde y=\tilde{\eta}(\tilde x,\tilde t)\},\\
\tilde{v}=\tilde\eta_{\tilde t} + \tilde{u}\tilde{\eta}_{\tilde x} &\quad &&\text{on }\{\tilde y=\tilde{\eta}(\tilde x, \tilde t)\},\\
\tilde{v}=0 &\quad &&\text{on }\{\tilde y=-\tilde{d}\}.
\end{aligned}
\]
Let $\lambda = 2\pi/L$ and perform the change of variables
\begin{equation}
    (x,y,t) = (\lambda\tilde x,\lambda\tilde y,\sqrt{\lambda}\tilde t).
\end{equation}
Then the functions $u,v,\eta,p,\varrho$ defined by
\begin{gather*}
(u,v,p,\varrho)(x,y,t) = (\sqrt\lambda\tilde u,\sqrt\lambda\tilde v,p_{\rm atm}+\lambda(\tilde p-p_{\rm atm}),\tilde\varrho)(\tilde x,\tilde y,\tilde t) \quad \text{and} \quad \eta(x,t) = \lambda\tilde\eta(\tilde x,\tilde t)
\end{gather*}
solve the $2\pi$-periodic problem \eqref{uv-1}--\eqref{imp} with $d = \lambda\tilde d$. Thus, $d$ is the nondimensional depth relative to the wavelength, and the shallow water regime corresponds to small $d$, that is, to wavelengths much larger than the depth. Stability results for shallow water models include those for the Korteweg--de Vries equation (see, e.g., \cite{Ben72,Bon87,McK77}, and also \cite{Con11} for its derivation as a shallow water equation) and the Camassa--Holm equation (cf., for instance, \cite{ConMol01,DurGey13,Len05}). The linear stability result in Theorem~\ref{linear stability laminar} does not require $d$ to be small: it holds for each fixed $d>0$, under the stated assumptions on the laminar velocity and density.
\end{remark}

\subsection*{Acknowledgments}
J. Chu was supported by the National Natural Science Foundation of China (Grant No. 12571168) and Zhejiang Provincial Natural Science Foundation of China (Grant No. LZ26A010006).
Q. Ding was supported by the National Natural Science Foundation of China (Grant No. 12601316) and the Shanghai Pujiang Program (Grant No. 25PJA044).

\subsection*{AI disclosure}
All ideas presented in this paper originate from the authors. Generative LLMs (in particular, ChatGPT 6.1 Terra and 6.2 Astra) were used mostly for proofreading and fixing minor inaccuracies, with the sole exception of the proof of Theorem~\ref{linear stability laminar}, where AI tools partly assisted in identifying the appropriate ODE system required to extend the ideas of \cite{FarIoa93} and \cite{VasVis20} to our more intricate situation. The authors take full responsibility for the contents of this article.

\subsection*{Declaration of interests.}
The authors report no conflict of interest.

\subsection*{Data availability statement.}
Data sharing is not applicable to this article, as no datasets were generated or analyzed during the current study.

\subsection*{Author ORCIDs}
\begin{itemize}
    \item Jifeng Chu: \href{https://orcid.org/0000-0002-8380-8878}{0000-0002-8380-8878};
    \item Qixing Ding: \href{https://orcid.org/0009-0006-2191-9923}{0009-0006-2191-9923};
    \item Luigi Roberti: \href{https://orcid.org/0000-0001-7678-7389}{0000-0001-7678-7389}.
\end{itemize}

\bibliographystyle{acm}
\bibliography{references}   

\end{document}